\documentclass[12pt]{amsart}

\usepackage[T1]{fontenc}
\usepackage[english]{babel}

\usepackage[expansion=false]{microtype}

\usepackage{amssymb}
\usepackage{mathtools}
\usepackage{mathrsfs}
\usepackage{bbm}
\usepackage{bm}
\usepackage{enumitem}

\usepackage{graphicx}
\usepackage{subcaption}
\usepackage{tikz}

\usetikzlibrary{arrows.meta,shapes.geometric}

\graphicspath{{Figures/}}

\usepackage{enumitem}
\setlist[enumerate,1]{label=(\arabic*)}

\usepackage[hidelinks]{hyperref}

\allowdisplaybreaks

\theoremstyle{plain}

\newtheorem{theorem}{Theorem}[section]
\newtheorem{proposition}[theorem]{Proposition}
\newtheorem{corollary}[theorem]{Corollary}
\newtheorem{lemma}[theorem]{Lemma}

\theoremstyle{definition}

\newtheorem{definition}[theorem]{Definition}

\newtheorem{example}[theorem]{Example}

\theoremstyle{remark}

\newtheorem{remark}[theorem]{Remark}

\allowdisplaybreaks

\newcommand{\cU}{\mathcal{U}}
\newcommand{\cV}{\mathcal{V}}
\newcommand{\cW}{\mathcal{W}}

\title[{Higher order cumulants of products}] {Higher order cumulants of products}

\author[munoz]{Daniel Munoz George}
\address{Department
  of Engineering and Science, Tecnologico de Monterrey, Guadalajara, Mexico}

\email{dmunozgeorge@tec.mx, dmunozgeorge@gmail.com} 


\begin{document}\thispagestyle{empty}

\begin{abstract}
We derive the corresponding formula for higher order free cumulants with products as arguments. This generalizes the results already obtained in first, second and third order case to arbitrary order.
\end{abstract}

\maketitle

\section{Introduction}

The present paper, lies within the theory of Free probability, initialized by Voiculescu \cite{V,VDN}, more concretely, in the framework of higher order free probability, a natural extension of Voiculescu's theory introduced in \cite{CollinsMingo2007}. In the last years, this theory has become an object of study due to its connection with other areas such as random matrices, quantum probability, operator algebras, combinatorics and mathematical physics to mention a few.

Initially, we consider a non-commutative probability space $(\mathcal{A},\varphi)$ where $\mathcal{A}$ is an algebra and $\varphi$ is a linear operator. This framework includes, for example, the space of random variables where the expectation takes the role of $\varphi$. In random matrices $\varphi$ can be given by the expectation of the normalized trace. Within this setting, emerges the concept of \textit{freeness}, a rule for computing moments of products in terms of the individual variables. More precisely, if $a_1, . . . , a_n$ are free random variables with vanishing first moments, that is, $\varphi(a_i)=0$ for all $i$, then $\varphi(a_1\cdots a_n) = 0$. In random matrices, the concept of freeness appears naturally as many ensembles have shown to behave as free elements if the dimension of the matrix becomes large. One of the first examples of this phenomena was Voiculescu's results on independent GUE random matrices \cite{V}. This result was later extended to other models, including Wigner matrices \cite{D} and Wishart matrices \cite{HP,CC}. This connection has led to a fruitful interplay between random matrix theory and free probability, allowing limiting spectral distributions and asymptotic moments to be studied using algebraic and combinatorial methods. The free cumulants, $\kappa_n$, introduced in \cite{Speicher1994}, are multilinear functionals that are uniquely determined
by $\varphi$ and viceversa. Their numerous properties often provide a simpler approach to the study of moments. For instance, in classical probability, all cumulants of a standard Gaussian random variable vanish except for the second cumulant, whereas its moments have a
more involved description. Another of the advantages of the free cumulants is their characterization of freeness through the vanishing of mixed cumulants. More precisely, a family of random variables $a_1,\dots,a_n$ is free if and only if all mixed free cumulants vanish: $\kappa_m(a_{i_1},\dots,a_{i_m})=0$ unless $i_1=i_2 =\cdots = i_m$. Naturally, understanding the cumulants whose entries are products of variables is desirable. This problem was answered in \cite[Theorem 2.2]{SpeicherKrawczyk1999}. For $m=\sum_{i=1}^r m_i$, we denote by $\gamma_{m_1,\dots,m_r}\in S_m$ the permutation with cycle decomposition
$$
(1,\dots,m_1)(m_1+1,\dots,m_1+m_2)\cdots
(m_1+\cdots+m_{r-1}+1,\dots,m).
$$
The theorem establishes that
\begin{equation}\label{Equation: First order cumulants of products}
\kappa_m(A_1,\dots,A_m)=\sum_{\pi \in NC(n)}\kappa_\pi(a_1,\dots,a_n),
\end{equation}
where the summation is over $\pi$ such that $\pi \vee \gamma_{n_1,\dots,n_m} =1_n$ with $n=\sum_{i=1}^m n_i$ and
$$A_i= \prod_{j=n_1+\cdots + n_{i-1}+1}^{n_1+\cdots +n_i} a_j.$$ 
In \cite{MingoSpeicherTan2009} is it shown that the condition $\pi \vee \gamma_{n_1,\dots,n_m} =1_n$ is equivalent to the condition $\pi^{-1}\gamma_{n}$ separates the points of $\{n_1,n_1+n_2,\dots,n_1+\cdots+n_m\}$. Here by separates it means that no cycle of $\pi^{-1}\gamma_{n}$ contains two or more elements of $\{n_1,n_1+n_2,\dots,n_1+\cdots+n_m\}$. The original result is shown in more generality providing a formula for $\kappa_{\tau}(A_1,\dots,A_m)$ for any $\tau\in NC(m)$. Our main result adheres to this direction as we provide a formula for the cumulants with product as entries in complete generality.

In a series of papers \cite{MS,MSS,CollinsMingo2007} the authors introduce the concept of a higher order probability space, together with their corresponding concepts of higher order free cumulants and higher order freeness. A higher order probability space is a pair $(\mathcal{A},(\varphi_n)_{n\geq 1})$ where $\mathcal{A}$ is a unital algebra and $(\varphi_n)_{n\geq 1}$ is a collection of multilinear functionals
\[
\varphi_n:
\underbrace{\mathcal{A}\times\cdots\times\mathcal{A}}_{n\text{ times}}
\to\mathbb{C}.
\]
As in the first order case, the higher order free cumulants are uniquely determined by the functionals $(\varphi_n)_{n\geq 1}$. For now, we omit the details, however we introduce formally the higher order free cumulants in Section \ref{Section: free cumulants}.

In \cite[Theorem 3]{MingoSpeicherTan2009} they provide the analogous result to Equation (\ref{Equation: First order cumulants of products}) for second order cumulants,

\begin{equation}\label{Equation: Second order cumulants of products}
\kappa_{r,s}(A_1,\dots,A_r,A_{r+1},\dots,A_{r+s})=\sum_{(\cV,\pi) \in PS_{NC}(p,q)}\kappa_{(\cV,\pi)}(a_1,\dots,a_{p+q}),
\end{equation}
where the summation is over $(\cV,\pi)$ such that $\pi^{-1}\gamma_{p,q}$ separates the points of $\{n_1,\dots,n_1+\cdots+n_{r+s}\}$ with $p=n_1+\cdots +n_r$ and $q=n_{r+1}+\cdots +n_{r+s}$. In this case, we are given a second order probability space $(\mathcal{A},\varphi_1,\varphi_2)$ and $\kappa_{r,s}$ are their corresponding second order cumulants.

The techniques used to prove (\ref{Equation: First order cumulants of products}) and (\ref{Equation: Second order cumulants of products}) are completely different, while in the first case the authors rely on the lattice structure of $NC(m)$ in the second case we lack of this property and therefore the authors resort to the topological description of $PS_{NC}(p,q)$.

For some time, there was no intention to replicate the proof of the first order case in higher order due to the lack of a suitable partial order in $PS(m)$. The techniques introduced in \cite{MingoSpeicherTan2009} were however, adaptable in higher order. With this in mind, in \cite{ArizmendiMunozSigarreta2026} the authors provided the analogous result for third order cumulants. Let $(\mathcal{A},\varphi,\varphi_2,\varphi_3)$ be a third order non-commutative probability space and elements $a_1,\dots a_{n_1+\dots +n_{r+s+t}} \in \mathcal{A}$ where $n_1,\dots, n_{r+s+t}$ are given positive integers. For $1\leq i\leq r+s+t$, let
$$A_i= \prod_{j=n_1+\cdots + n_{i-1}+1}^{n_1+\cdots +n_i} a_j.$$ 
Then
\begin{equation}\label{me}
\kappa_{r,s,t}(A_1,\dots,A_{r+s+t}) = \sum_{(\cV,\pi)\in PS_{NC}(p,q,l)}\kappa_{(\cV,\pi)}(a_1,\dots,a_{p+q+l})
\end{equation}
where the summation is over those $(\cV,\pi)\in PS_{NC}(p,q,l)$ such that $\pi^{-1}\gamma_{p,q,l}$ separates the points of $N \vcentcolon= \{n_1,n_1+n_2,\dots,n_1+\cdots +n_{r+s+t}\}$ with $p=n_1+\cdots+n_r$, $q=n_{r+1}+\cdots +n_{r+s}$ and $l=n_{r+s+1}+\cdots+n_{r+s+t}$.

It is evident that a constant condition holds: $\pi^{-1}\gamma$ separates $N$. However the techniques used in \cite{MingoSpeicherTan2009} and \cite{ArizmendiMunozSigarreta2026} rely on a deep understating of the topology of the set $PS_{NC}(p,q)$ and $PS_{NC}(p,q,l)$ which was not replicable in higher order cases. 

In the present work, we revisit the ideas used in \cite{SpeicherKrawczyk1999}. Concretely the proof of \cite{SpeicherKrawczyk1999} relies on the following properties:
\begin{enumerate}
    \item A partial order in $NC(n)$,
    \item The existence of a join operator $\vee$, and therefore a lattice structure,
    \item The Möbius inversion theorem,
    \item The existence of a map $\hat{\cdot}:NC(m)\rightarrow NC(n)$ that establishes an isomorphism between $NC(m)$ and the image of $\hat{\cdot}$. 
\end{enumerate}

Motivated by these ideas, our initial approach was to replicate the strategy of the first order case. The first obstacle was the absence
of a suitable lattice structure on the set of
non-crossing partitioned permutations. Nevertheless, to adhere as much as possible to the first order framework we tried to establish a suitable partial order on the set of non-crossing partitioned permutations. It was quite surprising that such an order had been previously defined in the second order case \cite[Section 6]{MingoSpeicherTan2009}. So, we extended the same order to arbitrary order and showed that it is indeed a partial order in $PS_{NC}(m_1,\dots,m_r)$. With this partial order the next step was constructing an analogue of the map induced by the join operation in the first order case. The existence of $\hat{\cdot}$ was also solved however the major problem we found is that moments cannot be expressed as a sum over $PS_{NC}(m_1,\dots,m_r)$, more concretely the equation
$$\varphi_{(\cU,\gamma)}(\Vec{a})=\sum_{\substack{(\cV,\pi)\in PS_{NC}(m_1,\dots,m_r) \\ (\cV,\pi)\leq (\cU,\gamma)}}\kappa_{(\cV,\pi)}(\Vec{a}),$$
is in general false since restricting to $PS_{NC}(m_1,\dots,m_r)$ excludes some partitioned permutations $(\cV,\pi)$ that are non-crossing with respect to $(\cU,\gamma)$ and hence must contribute to the moment-cumulant formula as defined in \cite[Section 7]{CollinsMingo2007}. We even give explicit examples of this in Appendix.

This observation led us to reconsidering our initial approach and ultimately to dispense this strategy. Instead, we exploit the algebraic properties of partitioned permutations, particularly their product and the additivity of
their lengths. This approach allows us to establish
a formula for higher-order free cumulants of products in full generality. The idea, however, keeps the essence of the first order case, M\"obius inversion is not used but instead the triangular structure of the moment-cumulant relation that defines cumulants uniquely. The map $\hat{\cdot}$ was also conserved. And the main idea behind the first order case: the reorganization of a sum indexed by objects of size
$n$ into a sum indexed by objects of size $m$. In our higher-order setting, this amounts to reorganizing a sum over partitioned permutations
in $PS(n)$ into a sum indexed by
partitioned permutations in $PS(m)$. Then by uniqueness of the cumulants whatever is inside the sum over $PS(m)$ must correspond to the cumulant of $\Vec{A}$.

We emphasize that the Appendix constitute a series of results that are not needed for the proof of our results. The Appendix is rather the result of our first approach which lead us to interesting properties such as the existence of a partial order in $PS_{NC}(m_1,\dots,m_r)$, the non-crossingness invariance under $\hat{\cdot}$ and the explicit examples where the original proof of first order case fails in higher orders.

\section{Main results}

We work in $PS(m)$, the set of partitioned permutations of $m$ elements. We also consider a sequence $n_1,n_2,\dots, n_m\in \mathbb{N}$ and we let $n=\sum_{i=1}^m n_i$. For each $1\leq i\leq m$ we let
$$A_i := a_{n_1+\cdots +n_{i-1}+1} \cdot a_{n_1+\cdots +n_{i-1}+2} \cdots a_{n_1+\cdots +n_{i}}.$$
We also let $T\in S_n$ be the permutation with cycle decomposition
$$T= T_1T_2\cdots T_m,$$
where the $i^{th}$ cycle $T_i$ of $T$ is
$$T_i:= (n_1+\cdots +n_{i-1}+1,\dots ,n_1+\cdots +n_{i}),$$
for any $1\leq i\leq m$.

As in first, second and third order case, we will consider a mapping
$$\hat{\cdot}:PS(m)\rightarrow PS(n),$$
that sends $(\cV,\pi)$ to $(\hat{\cV},\hat{\pi})\in PS(n)$. This map is a natural generalization of the lower order cases. Roughly speaking, the map $\hat{\cdot}$ expands each element $i\in[m]$ into the cycle $T_i$. We define $\hat{\cdot}$ in detail in Section \ref{Section: The embedding}, however let us give a simple example for a better comprehension of our results.

\begin{example}
Let $m=4$, $n_1=n_2=n_3=n_4=2$, so that
$$T=(1,2)(3,4)(5,6)(7,8).$$
Consider the partitioned permutation $(\cV,\pi)\in PS(4)$
given by
$$
\cV=\{\{1,3\},\{2,4\}\},\qquad
\pi=(1,3)(2)(4).
$$
Then
$$\hat{\cV}=\{\{1,2,5,6\},\{3,4,7,8\}\}$$
and
$$\hat{\pi}=(1,2,5,6)(3,4)(7,8).$$
In other words, the map $\hat{\cdot}$ preserves the
structure of the partitioned permutation while expanding each element into its corresponding cycle of $T$.
\end{example}
We are interested in computing the quantities $$\kappa_{(\cW,\sigma)}(\Vec{A}):=\kappa_{(\cW,\sigma)}(A_1,\dots,A_m),$$
in terms of the quantities
$$\kappa_{(\cV,\pi)}(\Vec{a}):=\kappa_{(\cV,\pi)}(a_1,\dots,a_n).$$
In here observe that $(\cW,\sigma)\in PS(m)$ while $(\cV,\pi)\in PS(n)$.

Our main theorem provides and answer to this question in complete generality.

\begin{theorem}\label{Theorem: Main theorem}
For any $(\cW,\sigma)\in PS(m)$ the following satisfies
\begin{equation}\label{Equation: cumulants with product as entries}
\kappa_{(\cW,\sigma)}(\Vec{A})=\sum_{\substack{(\cV,\pi)\in PS_{NC}(\hat{\cW},\hat{\sigma}) \\ \pi^{-1}\hat{\sigma}\text{ separates }N}}\kappa_{(\cV,\pi)}(\Vec{a}).
\end{equation}
Here $N=\{n_1,n_1+n_2,\dots ,n\}$ and $\pi^{-1}\hat{\sigma}$ separates $N$ means no cycle of $\pi^{-1}\hat{\sigma}$ contains more than one element from $N$.
\end{theorem}

If we consider $r\in\mathbb{N}$, $m_1,\dots,m_r\in \mathbb{N}$ such that $\sum_{i=1}^r m_i=m$ and we let
$$p_i:= n_{m_1+\cdots + m_{i-1}+1}+ \cdots + n_{m_1+\cdots + m_{i}},$$
for any $1\leq i\leq r$, then taking $(\cW,\sigma)=(1_m,\gamma_{m_1,\dots,m_r})$ we get
$$(\hat{\cW},\hat{\sigma})=(1_n,\gamma_{p_1,\dots,p_r}),$$
where $\gamma_{k_1,\dots,k_l}$ is the permutation in $S_{k_1+\cdots +k_l}$ with cycle decomposition
$$(1,\dots,k_1)(k_1+1,\dots,k_1+k_2)\cdots (k_1+\cdots +k_{l-1}+1,\dots,k_1+\cdots +k_l).$$
Since $PS_{NC}(1_n,\gamma_{p_1,\dots,p_r})=PS_{NC}(p_1,\dots,p_r)$ by definition we get the following corollary.

\begin{corollary}\label{Corollary: Main result 2}
For any $r$ and $m_1,\dots,m_r\geq 1$
\begin{equation}\label{Equation: product as entries 2}
\kappa_{m_1,\dots,m_r}(\Vec{A})=\sum_{\substack{(\cV,\pi)\in PS_{NC}(p_1,\dots,p_r) \\ \pi^{-1}\gamma_{p_1,\dots,p_r}\text{ separates }N}}\kappa_{(\cV,\pi)}(\Vec{a}).
\end{equation}
\end{corollary}

\begin{remark}
Corollary \ref{Corollary: Main result 2} automatically generalizes those results obtained in \cite{SpeicherKrawczyk1999}, \cite{MingoSpeicherTan2009} and \cite{ArizmendiMunozSigarreta2026}.
\end{remark}

\section{The set of non-crossing partitions and the free cumulants}\label{Section: First order case}

Let us give a brief recap of free probability, for a more detailed exposition we recommend \cite{NS}. A partition, $\pi$, of $m$ elements is a collection of disjoint sets $B_1,\dots,B_k$ whose union is $[m]:=\{1,\dots,m\}$. We use the notation $B_i\in \pi$. The set of partitions of $m$ elements is denoted $P(m)$. We can define a partial order in $P(m)$ by letting $\pi\leq\sigma$ if and only if every block of $\pi$ is contained in a block of $\sigma$. With this partial order we let $\pi\vee\sigma$ be the join of $\pi$ and $\sigma$ which is the smallest partition that is larger or equal than both $\pi$ and $\sigma$. The maximal element is always $1_m$ the partition with a unique block while the smallest element is $0_m$ the partition with $m$ blocks. Throughout this work whenever we write $\vee$ we refer to this operation. A partition is called crossing if there exist $1\leq i<j<k<l\leq m$ such that $i,k\in B_u$ and $j,l\in B_v$ for some $u\neq v$. A partition is non-crossing if it is not crossing and the set of non-crossing partitions is denoted $NC(m)$. The number of blocks of the partition is denoted $\#(\pi)$ and its length is defined as $|\pi|=m-\#(\pi)$.

A non-commutative probability space is a pair $(\mathcal{A},\varphi)$ where $\mathcal{A}$ is a unital algebra and $\varphi: \mathcal{A}\rightarrow \mathbb{C}$ is a linear functional such that $\varphi(1)=1$.

\begin{definition}\label{Definition: Free cumulants}
The free cumulants $\kappa_n$ are the multilinear functionals defined by the recursive relation
\begin{equation}
\varphi(a_1\cdots a_n)=\sum_{\pi\in NC(n)} \kappa_\pi(a_1,\dots,a_n),
\end{equation}
where
$$\kappa_\pi(a_1,\cdots,a_n):=\prod_{\substack{B\in \pi \\ B=\{i_1,\dots,i_l\} \\ i_1<\cdots <i_l}}\kappa_{|B|}(a_{i_1},\dots,a_{i_l}).$$
\end{definition}

\section{The set of permutations}\label{Section: Permutations}

In first order case it is enough to work with partitions (and non-crossing partitions), however, for higher order we switch our attention to permutations. Given a permutation $\pi\in S_m$ we let $|\pi|=m-\#(0_{\pi})$ be its length. Here $0_{\pi}$ is the partition whose blocks are the cycles of $\pi$. It is well known that $|\pi|$ coincides with the minimum number of transpositions required to express $\pi$ as a product of transpositions and therefore it satisfies the triangle inequality
$$|\pi\sigma|\leq |\pi|+|\sigma| \qquad \pi,\sigma\in S_m.$$
We always denote $e\in S_m$ the identity. It is convenient to remind that $|\pi|=0$ if and only if $\pi=e$. Given $\pi\in S_m$ and $N\subset [m]$ we let $\pi|_N\in S_m$ be the permutation obtained from preserving only the elements of $N$ of the cycles of $\pi$ and let any $i\notin N$ be a fixed point. This is well defined as pointed out in \cite[Definition 2.5]{ArizmendiMunozSigarreta2026}. For example if $\pi=(1,3,4)(2,5)\in S_5$ and $N=\{1,3\}$ then $\pi|_N=(1,3)(4)(2)(5)\in S_5$.

The following result is essentially the same as \cite[Lemma 6]{MingoSpeicherTan2009}, however the restricted partition defined in \cite{MingoSpeicherTan2009} is slightly distinct to our definition, and therefore we prefer to provide a proof for completeness.

\begin{proposition}\label{Proposition: Product opens whith restriction}
Let $N\subset [m]$ and $\sigma,\pi\in S_m$ be such that $\pi(i)=i$ for any $i\notin N$, then
$$(\sigma\pi)|_N = \sigma|_N \pi|_N.$$
\end{proposition}
\begin{proof}
If $i\notin N$ then $(\sigma\pi)|_N(i)=i = \sigma|_N(i)=\sigma|_N(\pi|_N(i)),$ thus both permutations are the same outside $N$. Let $i\in N$, and suppose $(\sigma\pi)|_N(i)=(\sigma\pi)^k(i)$, where
$$k=\min\{l\geq 1: (\sigma\pi)^l(i)\in N\}.$$
We claim $(\sigma\pi)^l(i)=\sigma^l(\pi(i))$ for any $1\leq l\leq k$. Indeed, if $1\leq l\leq k$ then
$$(\sigma\pi)^l(i)=\sigma\pi((\sigma\pi)^{l-1}(i))=\sigma((\sigma\pi)^{l-1}(i)),$$
where in last equality we used that $(\sigma\pi)^{l-1}(i)\notin N$ ans therefore $\pi$ fixes it. We can use the same argument recursively to get the desired result. On the other hand, observe that $\pi(i)\in N$ and therefore
$$\sigma|_N(\pi(i))=\sigma^k(\pi(i)),$$
because for any $1\leq l<k$ we have
$$\sigma^l(\pi(i))=(\sigma\pi)^l(i)\notin N \text{ and }\sigma^k(\pi(i))=(\sigma\pi)^k(i)\in N.$$
Hence
$$(\sigma\pi)|_N(i)=(\sigma\pi)^k(i)=\sigma^k(\pi(i))=\sigma|_N(\pi(i))=\sigma|_N(\pi|_N(i)),$$
where the last equality follows because $\pi|_N=\pi$ as $\pi$ fixes $i\notin N$.
\end{proof}

\begin{proposition}\label{Proposition: Geodesic condition when one is identity and other fixes N}
Let $N\subset [m]$ and $\sigma,\pi\in S_m$ be such that $\sigma|_N=e$ and $\pi(i)=i$ for any $i\notin N$, then
$$|\sigma\pi|=|\sigma|+|\pi|.$$
\end{proposition}
\begin{proof}
Since $\sigma|_N=e$ then every cycle of $\sigma$ in its cycle decomposition has at most one element from $N$. So we can write the cycle decomposition of $\sigma$ as follows:
$$(a_1,b^{(1)}_1,\dots,b^{(1)}_{r_1})\cdots (a_s,b^{(s)}_1,\dots,b^{(s)}_{r_s})C_1\cdots C_t,$$
where $N=\{a_1,\dots,a_s\}$, $b^{(u)}_v\notin N$ and $C_i$ is a cycle with no elements from $N$. Similarly we can write the cycle decomposition of $\pi$ as
$$(a_{i^{(1)}_1},\dots,a_{i^{(1)}_{p_1}})(a_{i^{(2)}_1},\dots,a_{i^{(2)}_{p_2}})\cdots (a_{i^{(l)}_1},\dots,a_{i^{(l)}_{p_l}}),$$
where we don't write the singletons $(i)$ for $i\notin N$ and each of the above cycles contains only elements from $N$. It is easy to note that the cycle of $\sigma\pi$ that contains $a_{i^{(1)}_1}$ is as follows:
$$(a_{i^{(1)}_1},b_1^{(i^{(1)}_2)},\cdots ,b_{r_{i^{(1)}_2}}^{(i^{(1)}_2)},a_{i^{(1)}_2},b_1^{(i^{(1)}_3)},\cdots ,b_{r_{i^{(1)}_3}}^{(i^{(1)}_3)},\dots,a_{i^{(1)}_{p_1}},b_1^{(i^{(1)}_{1})},\cdots,b_{r_{(i^{(1)}_{1})}}^{(i^{(1)}_{1})}),$$
this cycle is precisely the merging of the cycles of $\sigma$ that contains the elements of $N$ from the cycle $(a_{i^{(1)}_1},\dots,a_{i^{(1)}_{p_1}})$ of $\pi$. Thus any cycle of $\pi$ that contains only elements from $N$ produces a cycle of $\sigma\pi$. Note that the elements outside $N$ are easy to check as $\pi$ fixes theses elements and therefore $C_1,\dots,C_t$ are also cycles of $\sigma\pi$. Hence
$$\#(\sigma)=s+t \quad \#(\pi)=l+m-s \quad \#(\sigma\pi)=l+t,$$
Hence
$$|\sigma\pi|=m-l-t= (m-s-t)+(m-(l+m-s))=|\sigma|+|\pi|$$
\end{proof}

The followings results are purely about the join operator.

\begin{proposition}\label{Proposition: Join of minimal decomposition}
Let $\pi\in S_m$ be such that $\pi=\tau_1\cdots \tau_k$ is a minimal decomposition of $\pi$ into transpositions. Then
$$0_{\pi}=0_{\tau_1}\vee\cdots \vee 0_{\tau_k}.$$
\end{proposition}
\begin{proof}
We proceed by induction over $k$. The case $k=1$ follows immediately. Suppose it is true for $k-1$ and we prove it for $k$. Let $\delta=\tau_1\cdots\tau_{k-1}$, then we claim $|\delta|=k-1$, as otherwise $\pi=\delta\tau_k$ admits another decomposition into transpositions of smaller size. By induction hypothesis
\begin{equation}\label{Aux 1}
0_{\delta}=0_{\tau_1}\vee\cdots\vee 0_{\tau_{k-1}}.
\end{equation}
On the other hand, 
$$k=|\pi|=|\delta\tau_k|\leq |\delta|+|\tau_k|=k-1+1=k,$$
so it must be equality and therefore $|\delta\tau_k|=|\delta|+1$, which means $\tau_k$ merges two cycles of $\delta$, equivalently $\tau_k$ contains two elements from distinct cycles of $\delta$, thus
$$0_{\pi}=0_{\delta\tau_k}=0_{\delta}\vee 0_{\tau_k}=0_{\tau_1}\vee\cdots \vee 0_{\tau_{k-1}}\vee 0_{\tau_k},$$
as required, where the last equality follows from Equation \ref{Aux 1}.
\end{proof}

\begin{proposition}\label{Proposition: Join of equality in triangle inequality}
Let $\pi,\sigma\in S_m$, if $|\pi|+|\sigma|=|\pi\sigma|$ then $0_\pi\vee0_\sigma=0_{\pi\sigma}$.
\end{proposition}
\begin{proof}
Let $\pi=\tau_1\cdots \tau_k$ be a minimal decomposition into transpositions of $\pi$ so that $|\pi|=k$. By hypothesis
$$|\sigma|+k=|\pi\sigma|=|\tau_1\cdots \tau_k\sigma|,$$
however multiplying by a transposition always increase or decrease the length of a permutation by $1$, so it must be
$$|\tau_k\sigma|=|\sigma|+1$$
$$|\tau_{k-1}\tau_k\sigma|=|\tau_k\sigma|+1$$
$$\vdots$$
$$|\tau_1\cdots \tau_k\sigma|=|\tau_2\cdots \tau_k\sigma|+1$$
In other words, $\tau_i$ always merge two blocks of $\tau_{i+1}\cdots \tau_k\sigma$, which means $\tau_i$ contains elements from distinct blocks of $\tau_{i+1}\cdots \tau_k\sigma$ for any $1\leq i\leq k$. Thus
$$0_{\tau_k\sigma}=0_{\tau_k}\vee 0_\sigma$$
$$0_{\tau_{k-1}\tau_k\sigma}=0_{\tau_{k-1}}\vee 0_{\tau_k\sigma}=0_{\tau_{k-1}}\vee 0_{\tau_k}\vee 0_\sigma$$
$$\vdots$$
$$0_{\pi\sigma}=0_{\tau_1\cdots \tau_k\sigma}=0_{\tau_1}\vee \cdots \vee 0_{\tau_k}\vee 0_{\sigma},$$
from where we conclude by Proposition \ref{Proposition: Join of minimal decomposition}.
\end{proof}

\section{The set of non-crossing partitioned permutations}

In first order case, the free cumulants are defined via the set of non-crossing partitions. In higher orders, the free cumulants are defined via the set of non-crossing partitioned permutations instead. The following is a compendium from \cite{CollinsMingo2007}, and we refer the reader to this work for further details.

The set of partitioned permutations in $m$ elements, $PS(m)$, consists of all pairs $(\cV,\pi)\in P(m)\times S_m$ where $0_{\pi}\leq \cV$. In \cite{CollinsMingo2007}, the authors let the length of $(\cV,\pi)\in PS(m)$ to be 
$$|(\cV,\pi)|:=2|\cV|-|\pi|,$$
where $|\cV|=m-\#(\cV)$ and $|\pi|$ is defined as in Section \ref{Section: Permutations}.

The length in $PS(m)$ also satisfies the triangle inequality, see \cite[Lemma 4.7]{CollinsMingo2007} for instance:
$$|(\cV\vee \cW,\pi\sigma)|\leq |(\cV,\pi)|+|(\cW,\sigma)|,$$
for any $(\cV,\pi),(\cW,\sigma)\in PS(m)$.

With this in mind, we define the product in $PS(m)$ as follows.
\[
(\cV,\pi)\cdot(\cW,\sigma)=
\begin{cases}
(\cV\vee\cW,\pi\sigma), & \text{if } |(\cV\vee \cW,\pi\sigma)|= |(\cV,\pi)|+|(\cW,\sigma)|,\\
0,   & \text{otherwise}.
\end{cases}
\]

\begin{remark}
The product defined in $PS(m)$ is associative as proved in \cite[Proposition 4.10]{CollinsMingo2007}.
\end{remark}

The following Lemma is a direct consequence of the definition of the product and \cite[Theorem 5.6]{CollinsMingo2007}.

\begin{lemma}\label{Lemma: Equivalence of the product in PS}
Let $(\cV,\pi),(\cU,\gamma)\in PS(m)$, then all of the following are equivalent.
\begin{enumerate}
    \item $(\cV,\pi)\cdot (0_{\pi^{-1}\gamma},\pi^{-1}\gamma)=(\cU,\gamma)$.
    \item $\cV\vee 0_{\pi^{-1}\gamma}=\cU$ and $|(\cV,\pi)|+|\pi^{-1}\gamma|=|(\cU,\gamma)|$.
    \item $\cV\vee 0_{\pi^{-1}\gamma}=\cU$, $\#(\pi)+\#(\pi^{-1}\gamma)+\#(\gamma)=m+2\#(\pi\vee\pi^{-1}\gamma)$ and $\#(\pi)-\#(\pi\vee\pi^{-1}\gamma)=\#(\cV)-\#(\cV\vee 0_{\pi^{-1}\gamma})$.
\end{enumerate}
\end{lemma}

With the previous concepts, we can now introduce the notion of a non-crossing partitioned permutation.

\begin{definition}
We say $(\cV,\pi)\in PS(m)$ is \textit{non-crossing} with respect to $(\cU,\gamma)$ if
$$(\cV,\pi)\cdot (0_{\pi^{-1}\gamma},\pi^{-1}\gamma) = (\cU,\gamma).$$
The set of non-crossing partitioned permutations with respect to $(\cU,\gamma)$ will be denoted $PS_{NC}(\cU,\gamma)$. If $(U,\gamma)=(1_m,\gamma_{m_1,\dots,m_r})$ then we say $(\cV,\pi)$ is a non-crossing partitioned permutation in the $(m_1,\dots,m_r)$-annulus and the set is denoted by $PS_{NC}(m_1,\dots,m_r)$.
\end{definition}

\section{The embedding of $PS(m)$ into $PS(n)$}\label{Section: The embedding}

From now on we fixed $m<n$ and $n_1,\dots,n_m\in \mathbb{N}$ with $n=\sum_i n_i$. We let $T\in S_n$ be the permutation with cycle decomposition
$$(1,\dots,n_1)(n_1+1,\dots,n_1+n_2)\cdots (n_1+\cdots +n_{m-1}+1,\dots ,n),$$
we label the $i^{th}$ cycle of $T$ as
$$T_i:= (n_1+\cdots +n_{i-1}+1,\dots ,n_1+\cdots +n_{i}).$$
We also let $N=\{n_1,n_1+n_2,\dots,n\}$. As in first order case, we want to define a map $\hat{\cdot}$ that sends elements from $PS(m)$ into $PS(n)$. The map is a natural extension of the one defined in first, second and third order case (see \cite[Notation 2.1]{SpeicherKrawczyk1999}, \cite[Definition 9]{MingoSpeicherTan2009} and \cite[Remark and notation 3.2]{ArizmendiMunozSigarreta2026} respectively).

\begin{definition}\label{Definition: Hat in S_m}
We let $\hat{\cdot}: S_m \rightarrow S_n$ be given as follows. For $\pi\in S_m$ we let $\hat{\pi}$ in $S_n$ be given by
\[
\hat{\pi}(i):=
\begin{cases}
i+1, & \text{if } i\notin N,\\
n_1+\cdots +n_{\pi(j)-1}+1, & \text{if } i=n_1+\cdots +n_j\in N.
\end{cases}
\]
\end{definition}

\begin{remark}\label{Remark: Hat de pi determined}
Observe that if $(i_1,\dots,i_l)$ is a cycle of $\pi$ then $\hat{\pi}$ has the cycle $T_{i_1}\cup \cdots \cup T_{i_l}$ where the merging of two cycles of $T$ means the last element of the first cycle is send to the first element of the consecutive one, the order of all other elements remains as in $T$.
\end{remark}

We extend naturally $\hat{\cdot}$ to the set of partitioned permutations as follows.

\begin{definition}\label{Definition: Hat in PS(m)}
We let $\hat{\cdot}: PS(m) \rightarrow PS(n)$ be given as follows. For $(\cV,\pi)\in PS(m)$ we let $\widehat{(\cV,\pi)}:=(\hat{\cV},\hat{\pi})\in PS(n)$ be as follows: $\hat{\pi}$ is defined as before and $u,v\in [m]$ are in the same block of $\cV$ if and only if $T_u$ and $T_v$ are in the same block of $\hat{\cV}$.

\end{definition}

\begin{remark}
The map $\hat{\cdot}:PS(m)\rightarrow PS(n)$ is well defined because $\hat{\pi}$ is uniquely determined as mentioned in Remark \ref{Remark: Hat de pi determined}. Also if $(i_1,\dots,i_l)\in \pi$ is a cycle of $\pi$ then $\{i_1,\dots,i_l\}\subset B\in \cV$, therefore $T_{i_1}\cup \cdots \cup T_{i_l}$ is contained in some block of $\hat{\cV}$, however $T_{i_1}\cup \cdots \cup T_{i_l}$ is a cycle of $\hat{\pi}$ as pointed out in Remark \ref{Remark: Hat de pi determined}, thus $0_{\hat{\pi}}\leq \hat{\cV}$ and therefore $Im(\hat{\cdot})\subset PS(n)$.
\end{remark}

Throughout the remainder of this paper, we use the notation $\hat{\cdot}$ for both maps introduced in
Definitions \ref{Definition: Hat in S_m} and
\ref{Definition: Hat in PS(m)}. Sometimes, we may even use $\hat{\cdot}$ to denote the map from $P(m)$ to $P(n)$ that sends $\cV$ into $\hat{\cV}$ defined as in Definition \ref{Definition: Hat in PS(m)}. In either case, the intended meaning will be clear from the context.

\begin{lemma}\label{Lemma: Bijection of hat}
Let $\hat{\cdot}: PS(m)\rightarrow PS(n)$ be as defined in Definition \ref{Definition: Hat in PS(m)}. Then $\hat{\cdot}$ is injective and
$$Im(\hat{\cdot})=\{(\cW,\sigma)\in PS(n): \sigma(i)=i+1 \forall i\notin N\}.$$
\end{lemma}
\begin{proof}
We prove first both $\hat{\cdot}:S_m\rightarrow S_n$ and $\hat{\cdot}:P(m)\rightarrow P(n)$ are injective, that automatically proves $\hat{\cdot}: PS(m)\rightarrow PS(n)$ is injective. Let $\sigma$ and $\pi$ in $S_m$ be such that $\hat{\pi}=\hat{\sigma}$. Let $\Psi : [m]\rightarrow N$ be given by $\Psi(i)=n_1+\cdots +n_{i}$, then it follows easily from the definition of $\hat{\pi}$ that
$$\hat{\pi}\Psi(j)=T\Psi\pi(j),$$
for any $j\in [m]$ and the same for $\hat{\sigma}$. The maps $T$ and $\Psi$ are clearly invertible, thus 
$$\pi(j)=\Psi^{-1}T^{-1}\hat{\pi}\Psi(j)=\Psi^{-1}T^{-1}\hat{\sigma}\Psi(j)=\sigma(j),$$
for any $j\in [m]$. The injectivity of $\hat{\cdot}:P(m)\rightarrow P(n)$ follows directly from the definition: if $\hat{\cV}=\hat{\cW}$ then $u$ and $v$ are in the same block of $\cV$ if and only if $T_u$ and $T_v$ are in the same block of $\hat{\cV}$ if and only if they are in the same block of $\hat{\cW}$ if and only if $u$ and $v$ are in the same block of $\cW$. Now we prove the claim about the image. Let $(\cV,\pi)\in PS(m)$ then $(\hat{\cV},\hat{\pi})\in PS(n)$ is such that $\hat{\pi}(i)=i+1$ for any $i\notin N$ by definition, this proves
$$Im(\hat{\cdot})\subset\{(\cW,\sigma)\in PS(n): \sigma(i)=i+1 \forall i\notin N\}.$$
Now let $(\cW,\sigma)\in PS(n)$ be such that $\sigma(i)=i+1$ for all $i\notin N$, note that $T(i)=i+1=\sigma(i)$ for all $i\notin N$, hence $T^{-1}\sigma(i)=i$ for all $i\notin N$, hence $T^{-1}\sigma$ leaves $N$ invariant and therefore $\pi:= \Psi^{-1}T^{-1}\sigma\Psi$ is well defined. We claim $\hat{\pi}=\sigma$. Indeed, as noted before
$$\hat{\pi}\Psi(j) = T\Psi\pi(j),$$
for all $j\in [m]$, thus by definition of $\pi$,
$$\hat{\pi}\Psi(j) = T\Psi\Psi^{-1}T^{-1}\sigma\Psi(j)=\sigma\Psi(j),$$
for all $j\in [m]$. We conclude $\hat{\pi}(i)=\sigma(i)$ for any $i\in N$. Finally if $i\notin N$ we have $\hat{\pi}(i)=i+1=\sigma(i)$ which proves $\hat{\pi}=\sigma$. Now we find $\cV\in P(m)$ such that $\hat{\cV}=W$. Note that $\cW$ is union of cycles of $\sigma$ and since $\hat{\pi}=\sigma$ then the cycles of $\sigma$ are union of cycles of $T$, thus
$$0_T \leq 0_\sigma \leq W.$$
Hence we can define $\cV$ as $u$ and $v$ are in the same block of $\cV$ if and only if $T_u$ and $T_v$ are in the same block of $\cW$, by definition
$$\hat{\cV}=\cW.$$
Finally observe that if $u$ and $v$ are in the same block of $\pi$ then $T_u$ and $T_v$ are in the same cycle of $\sigma$ and therefore $T_u$ and $T_v$ are in the same block of $\cW$ which implies $u$ and $v$ are in the same block of $\cV$, this proves $0_{\pi}\leq \cV$, so we have found $(\cV,\pi)\in PS(m)$ such that $(\hat{\cV},\hat{\pi})=(\cW,\sigma)$ which proves
$$\{(\cW,\sigma)\in PS(n): \sigma(i)=i+1 \forall i\notin N\}\subset Im(\hat{\cdot}).$$
\end{proof}

The following lemma establishes the compatibility of the map $\hat{\cdot}$ with the product.

\begin{lemma}\label{Lemma: Hat and product compatibility}
Let $(\cV,\pi),(\cU,\gamma)\in PS(m)$ then
$$(\cV,\pi)\cdot (0_{\pi^{-1}\gamma},\pi^{-1}\gamma)=(\cU,\gamma),$$
if and only if
$$(\hat{\cV},\hat{\pi})\cdot (0_{\hat{\pi}^{-1}\hat{\gamma}},\hat{\pi}^{-1}\hat{\gamma})=(\hat{\cU},\hat{\gamma}).$$
\end{lemma}
\begin{proof}
Thanks to Lemma \ref{Lemma: Equivalence of the product in PS} it is enough to show
$$\cV\vee 0_{\pi^{-1}\gamma}=\cU \Leftrightarrow \hat{\cV}\vee 0_{\hat{\pi}^{-1}\hat{\gamma}}=\hat{\cU},$$
and 
$$|(\cV,\pi)|+|\pi^{-1}\gamma|=|(\cU,\gamma)| \Leftrightarrow |(\hat{\cV},\hat{\pi})|+|\hat{\pi}^{-1}\hat{\gamma}|=|(\hat{\cU},\hat{\gamma})|.$$
For the first part it will be enough to prove $\widehat{\cV\vee 0_{\pi^{-1}\gamma}}=\hat{\cV}\vee 0_{\hat{\pi}^{-1}\hat{\gamma}}$ thanks to the injectivity of $\hat{\cdot}$. Indeed, let $\Psi :[m]\rightarrow N$ defined by $\Psi(i)=n_1+\cdot +n_i$. Note that for $i\in [m]$,
$$\hat{\pi}^{-1}\hat{\gamma}(n_1+\cdots +n_i)=\hat{\pi}^{-1}(n_1+\cdots +n_{\gamma(i)-1}+1)=n_1+\cdots +n_{\pi^{-1}\gamma(i)}.$$
Thus $\hat{\pi}^{-1}\hat{\gamma}\Psi(i)=\Psi\pi^{-1}\gamma(i)$ for any $i\in [m]$. Let $(i_1,\dots,i_l)$ be a cycle of $\pi^{-1}\gamma$ then
$$\Psi(i_2)=\Psi\pi^{-1}\gamma(i_1)=\hat{\pi}^{-1}\hat{\gamma}\Psi(i_1),$$
thus $(\Psi(i_1),\Psi(i_2),\dots,\Psi(i_l))$ is a cycle of $\hat{\pi}^{-1}\hat{\gamma}$. Further, $\hat{\pi}^{-1}\hat{\gamma}(i)=\hat{\pi}^{-1}(i+1)=i$ for any $i\notin N$. From the last fact, we automatically know all cycles of $\hat{\pi}^{-1}\hat{\gamma}$ contain only elements from $N$ or are singletons. Thus any cycle of $\hat{\pi}^{-1}\hat{\gamma}$ that is not a singleton looks like
$$(\Psi(i_1),\Psi(i_2),\dots,\Psi(i_l)),$$
for some $i_1,\dots,i_l\in [m]$ because $\Psi$ is a bijection. Proceeding as before it is easy to check that $(i_1,\dots,i_l)$ is a cycle of $\pi^{-1}\gamma$. This proves that $u$ and $v$ are in the same cycle of $\pi^{-1}\gamma$ if and only if $\Psi(u)$ and $\Psi(v)$ are in the same cycle of $\hat{\pi}^{-1}\hat{\gamma}$. Further it also proves that
\begin{equation}\label{Aux 18}
|\hat{\pi}^{-1}\hat{\gamma}|=n-\#(\hat{\pi}^{-1}\hat{\gamma})=n-(\#(\pi^{-1}\gamma)+n-m)=|\pi^{-1}\gamma|. 
\end{equation}
Similarly $u$ and $v$ are in the same block of $\cV$ $\Leftrightarrow$ $T_u$ and $T_v$ are in the same block of $\hat{\cV}$ $\Leftrightarrow$ $\Psi(u)$ and $\Psi(v)$ are in the same block of $\hat{\cV}$. If we write $u\sim_{W} v$ if and only if $u$ and $v$ are in the same block of $W$ then $\sim_W$ is an equivalence relation and we have proved
$$u\sim_{\cV} v \Leftrightarrow \Psi(u)\sim_{\hat{\cV}} \Psi(v),$$
and
$$u\sim_{0_{\pi^{-1}\gamma}} v \Leftrightarrow \Psi(u)\sim_{0_{\hat{\pi}^{-1}\hat{\gamma}}} \Psi(v).$$
However, by definition $\sim_{\cV\vee 0_{\pi^{-1}\gamma}}$ is the equivalence relation generated by $\sim_{\cV}$ and $\sim_{0_{\pi^{-1}\gamma}}$, therefore
\begin{equation}\label{Aux 19}
u\sim_{\cV\vee 0_{\pi^{-1}\gamma}} v \Leftrightarrow \Psi(u)\sim_{\hat{\cV}\vee 0_{\hat{\pi}^{-1}\hat{\gamma}}} \Psi(v).
\end{equation}
To conclude observe that 
$$0_T \leq \hat{\cV} \leq \hat{\cV}\vee 0_{\hat{\pi}^{-1}\hat{\gamma}},$$
and therefore each block of $\hat{\cV}\vee 0_{\hat{\pi}^{-1}\hat{\gamma}}$ is a union of cycles of $T$. Since $\Psi(u)\in T_u$ then from (\ref{Aux 19})
\begin{eqnarray*}
u\sim_{\cV\vee 0_{\pi^{-1}\gamma}} v &\Leftrightarrow & \Psi(u)\sim_{\hat{\cV}\vee 0_{\hat{\pi}^{-1}\hat{\gamma}}} \Psi(v) \\
&\Leftrightarrow & T_u \text{ and }T_v \text{ are in the same block of }\hat{\cV}\vee 0_{\hat{\pi}^{-1}\hat{\gamma}}.
\end{eqnarray*}
From the last equivalences we show that $\hat{\cV}\vee 0_{\hat{\pi}^{-1}\hat{\gamma}}$ has a block of the form $0_{T_{i_1}\cup \cdots \cup T_{i_l}}$ if and only if $\cV\vee 0_{\pi^{-1}\gamma}$ has a block $\{i_1,\dots,i_l\}$, but the latest happens if and only if $\widehat{\cV\vee 0_{\pi^{-1}\gamma}}$ has the block $0_{T_{i_1}\cup \cdots \cup T_{i_l}}$. This proves $\widehat{\cV\vee 0_{\pi^{-1}\gamma}}=\hat{\cV}\vee 0_{\hat{\pi}^{-1}\hat{\gamma}}$ as desired. Now we prove the second part. Note 
\begin{eqnarray*}
|(\cV,\pi)|&=& 2|\cV|-|\pi| \\
&=&2(m-\#(\cV))-m+\#(\pi) \\
&=&m-2\#(\hat{\cV})+\#(\hat{\pi}) \\
&=& m-n+2|\hat{\cV}|-|\hat{\pi}| \\
&=& m-n+|(\hat{\cV},\hat{\pi})|.
\end{eqnarray*}
Where we use that $\#(\cV)=\#(\hat{\cV})$ and $\#(\pi)=\#(\hat{\pi})$ by definition. We conclude that
\begin{eqnarray*}
|(\cV,\pi)|+|\pi^{-1}\gamma|=|(\cU,\gamma)| &\Leftrightarrow & |(\hat{\cV},\hat{\pi})|+m-n+|\hat{\pi}^{-1}\hat{\gamma}|=|(\hat{\cU},\hat{\gamma})|+m-n \\
&\Leftrightarrow & |(\hat{\cV},\hat{\pi})|+|\hat{\pi}^{-1}\hat{\gamma}|=|(\hat{\cU},\hat{\gamma})|,
\end{eqnarray*}
where we used Equation (\ref{Aux 18}). This concludes the proof.
\end{proof}

We are ready to prove the main result of this section which is crucial for the proof of the main theorem.

\begin{lemma}\label{Lemma: Equivalence of double sums preliminaries}
Let $(\cU,\gamma)\in PS(m)$ and $(\cV,\pi)\in PS(n)$, then
$$(\cV,\pi)\cdot(0_{\pi^{-1}\hat{\gamma}},\pi^{-1}\hat{\gamma})=(\hat{\cU},\hat{\gamma})$$ if and only if there exist a unique $(\cW,\sigma)\in PS(m)$ such that
\begin{enumerate}[label=\roman*)]
    \item $(\cW,\sigma)\cdot (0_{\sigma^{-1}\gamma},\sigma^{-1}\gamma)=(\cU,\gamma),$
    \item $(\cV,\pi)\cdot (0_{\pi^{-1}\hat{\sigma}},\pi^{-1}\hat{\sigma})=(\hat{\cW},\hat{\sigma})$, and,
    \item $(\pi^{-1}\hat{\sigma})|_N=e$.
\end{enumerate}
\end{lemma}
\begin{proof}
We prove first $\Rightarrow$. Let $\beta=(\pi^{-1}\hat{\gamma})|_N$ and $\alpha=\pi^{-1}\hat{\gamma}\beta^{-1}$.
Note that $\beta^{-1}(i)=i$ for any $i\notin N$ and $\beta^{-1}|_N=\beta^{-1}$ by definition of the restriction and therefore by Proposition \ref{Proposition: Product opens whith restriction}
$$\alpha|_N=(\pi^{-1}\hat{\gamma}\beta^{-1})|_N=(\pi^{-1}\hat{\gamma})|_N\beta^{-1}=(\pi^{-1}\hat{\gamma})|_N(\pi^{-1}\hat{\gamma})|_N^{-1}=e.$$
Observe that $\beta$ also fixes elements outside $N$, thus by Proposition \ref{Proposition: Geodesic condition when one is identity and other fixes N} it follows that
\begin{equation}\label{Aux 12}
|\pi^{-1}\hat{\gamma}|=|\alpha\beta|=|\alpha|+|\beta|,
\end{equation}
combining this fact with Proposition \ref{Proposition: Join of equality in triangle inequality} it follows that
\begin{equation}\label{Aux 11}
0_{\alpha}\vee 0_{\beta}= 0_{\pi^{-1}\hat{\gamma}}.
\end{equation}
From Equations (\ref{Aux 11}) and (\ref{Aux 12}) and Lemma \ref{Lemma: Equivalence of the product in PS} we conclude that
$$(0_\alpha,\alpha)\cdot (0_\beta,\beta)=(0_{\pi^{-1}\hat{\gamma}},\pi^{-1}\hat{\gamma}),$$
therefore by hypothesis
$$(\cV,\pi)\cdot(0_\alpha,\alpha)\cdot (0_\beta,\beta)=(\hat{\cU},\hat{\gamma}).$$
Using that the product is associative we conclude that there exist $(\Tilde{W},\Tilde{\sigma})\in PS(n)$ such that
\begin{equation}\label{Aux 13}
(\cV,\pi)\cdot(0_\alpha,\alpha)=(\Tilde{W},\Tilde{\sigma})
\end{equation}
and
\begin{equation}\label{Aux 14}
(\Tilde{W},\Tilde{\sigma})\cdot (0_\beta,\beta)=(\hat{\cU},\hat{\gamma}).
\end{equation}
From Equation (\ref{Aux 13}) and Lemma \ref{Lemma: Equivalence of the product in PS} we have that
$$\cV\vee 0_\alpha=\Tilde{W} \text{ and } \pi\alpha=\Tilde{\sigma}.$$

Observe that $\pi\alpha=\hat{\gamma}\beta^{-1}$ and therefore as $\beta$ fixes $i\notin N$ and $\hat{\gamma}(i)=i+1$ for any $i\notin N$ we conclude $\pi\alpha(i)=i+1$ for any $i\notin N$ thus by Lemma \ref{Lemma: Bijection of hat} there exist $\sigma\in S_m$ such that $\hat{\sigma}=\pi\alpha$. Hence $\Tilde{W}\geq 0_{\Tilde{\sigma}}=0_{\pi\alpha}=0_{\hat{\sigma}}$, and since the cycles of $\hat{\sigma}$ are union of cycles of $T$ it follows that the blocks of $\Tilde{W}$ are union of cycles of $T$, so we can define $\cW\in P(m)$ be given by: $u$ and $v$ are in the same block of $\cW$ if and only $T_u$ and $T_v$ are in the same block of $\Tilde{W}$. Hence by definition $\hat{\cW}=\Tilde{W}$. Note that if $u$ and $v$ are in the same cycle of $\sigma$ then $T_u$ and $T_v$ are in the same cycle of $\hat{\sigma}=\Tilde{\sigma}$, thus $T_u$ and $T_v$ are in the same block of $\Tilde{W}$ which implies $u$ and $v$ are in the same block of $\cW$, so $0_{\sigma}\leq \cW$. So we have found $(\cW,\sigma)\in PS(m)$. We claim $(\cW,\sigma)$ satisfies $i),ii)$ and $iii)$. Indeed, note that $\hat{\sigma}=\pi\alpha=\hat{\gamma}\beta^{-1}$, thus $\beta=\hat{\sigma}^{-1}\hat{\gamma}$, therefore from Equation (\ref{Aux 14}) it follows
$$(\hat{\cW},\hat{\sigma})\cdot (0_{\hat{\sigma}^{-1}\hat{\gamma}},\hat{\sigma}^{-1}\hat{\gamma})=(\hat{\cU},\hat{\gamma}),$$
however by Lemma \ref{Lemma: Hat and product compatibility} this implies
$$(\cW,\sigma)\cdot (0_{\sigma^{-1}\gamma},\sigma^{-1}\gamma)=(\cU,\gamma),$$
which proves $i)$. Further by Equation (\ref{Aux 13}) and the fact that $\alpha=\pi^{-1}\hat{\sigma}$ it follows
$$(\cV,\pi)\cdot (0_{\pi^{-1}\hat{\sigma}},\pi^{-1}\hat{\sigma})=(\cV,\pi)\cdot (0_\alpha,\alpha)=(\Tilde{W},\Tilde{\sigma})=(\hat{\cW},\hat{\sigma}),$$
which proves $ii)$. Finally 
$$(\pi^{-1}\hat{\sigma})|_N=\alpha|_N=e,$$
where the last equality was proved at the beginning of the proof. This proves $iii)$. To finish we need to prove $(\cW,\sigma)\in PS(m)$ is unique. Suppose there exist another $(\cW_2,\sigma_2)\in PS(m)$ that satisfies $i),ii)$ and $iii)$. Let $\alpha_2=\pi^{-1}\hat{\sigma_2}$ and $\beta_2=\hat{\sigma_2}^{-1}\hat{\gamma}$. Observe that for $i\notin N$, $\beta_2(i)=\hat{\sigma_2}^{-1}\hat{\gamma}(i)=\hat{\sigma_2}^{-1}(i+1)=i$, thus by Proposition \ref{Proposition: Product opens whith restriction} it follows
$$\beta=(\pi^{-1}\hat{\gamma})|_N=(\alpha_2\beta_2)|_N=\alpha_2|_N\beta_2|_N=e\beta_2|_N=\beta_2|_N=\beta_2,$$
where the last equality follows because $\beta_2$ fixes $i\notin N$. It follows
$$\alpha_2=\pi^{-1}\hat{\gamma}\beta_2^{-1}=\pi^{-1}\hat{\gamma}\beta^{-1}=\alpha.$$
Using the previous we obtain 
$$\hat{\sigma_2}=\pi\alpha_2=\pi\alpha=\hat{\sigma},$$
from where $\sigma_2=\sigma$ thanks to the injectivity of $\hat{\cdot}$. On the other hand,
$$\hat{\cW_2}=\cV\vee 0_{\pi^{-1}\hat{\sigma_2}}=\cV\vee 0_{\pi^{-1}\hat{\sigma}}=\hat{\cW},$$
from where we conclude $\cW_2=\cW$ as before. 

Now we prove $\Leftarrow$. Let $(\cW,\sigma)\in PS(m)$ that satisfies $i),ii)$ and $iii)$. Then from $i)$ and Lemma \ref{Lemma: Hat and product compatibility}
\begin{equation}\label{Aux 15}
(\hat{\cU},\hat{\gamma})=(\hat{\cW},\hat{\sigma})\cdot (0_{\hat{\sigma}^{-1}\hat{\gamma}},\hat{\sigma}^{-1}\hat{\gamma})=(\cV,\pi)\cdot (0_{\pi^{-1}\hat{\sigma}},\pi^{-1}\hat{\sigma})\cdot (0_{\hat{\sigma}^{-1}\hat{\gamma}},\hat{\sigma}^{-1}\hat{\gamma}),
\end{equation}
where the last equality follows from $ii)$. Finally by $iii)$, $(\pi^{-1}\hat{\sigma})|_N=e$, and $\hat{\sigma}^{-1}\hat{\gamma}(i)=\hat{\sigma}^{-1}(i+1)=i$ for any $i\notin N$, thus from Proposition \ref{Proposition: Geodesic condition when one is identity and other fixes N} it follows
\begin{equation}\label{Aux 16}
|\pi^{-1}\hat{\gamma}|=|\pi^{-1}\hat{\sigma}\hat{\sigma}^{-1}\hat{\gamma}|=|\pi^{-1}\hat{\sigma}|+|\hat{\sigma}^{-1}\hat{\gamma}|.
\end{equation}
The last equality combined with Proposition \ref{Proposition: Join of equality in triangle inequality} yields
\begin{equation}\label{Aux 17}
0_{\pi^{-1}\hat{\gamma}}=0_{\pi^{-1}\hat{\sigma}}\vee 0_{\hat{\sigma}^{-1}\hat{\gamma}}.
\end{equation}
Combining Equations (\ref{Aux 16}) and (\ref{Aux 17}) with Lemma \ref{Lemma: Equivalence of the product in PS} yields
$$(0_{\pi^{-1}\hat{\sigma}},\pi^{-1}\hat{\sigma})\cdot (0_{\hat{\sigma}^{-1}\hat{\gamma}},\hat{\sigma}^{-1}\hat{\gamma})=(0_{\pi^{-1}\hat{\gamma}},\pi^{-1}\hat{\gamma}),$$
and combining the last Equation with Equation (\ref{Aux 15}) gives
$$(\hat{\cU},\hat{\gamma})=(\cV,\pi)\cdot (0_{\pi^{-1}\hat{\gamma}},\pi^{-1}\hat{\gamma}),$$
as desired.
\end{proof}

\section{Higher order free cumulants and proof of main theorem}\label{Section: free cumulants}

Following the same ideas of the first order case discussed in Section \ref{Section: First order case}, the higher order free cumulants are defined via a recursive relation between a functional and the cumulants indexed by the set of non-crossing partitioned permutations. The following definitions and notations are a literature review of \cite[Section 7]{CollinsMingo2007}.

\begin{definition}
A \textit{higher-order non-commutative probability space}, $(\mathcal{A},(\varphi_n)_{n\geq 1})$ consists of a unital algebra $\mathcal{A}$ and a collection $\varphi=(\varphi_n)_{n\in\mathbb{N}}$ of maps
\[
\varphi_n:
\underbrace{\mathcal{A}\times\cdots\times\mathcal{A}}_{n\text{ times}}
\to\mathbb{C},
\]
which are linear and tracial in each of its $n$ arguments and which are symmetric under exchange of its $n$ arguments and which satisfy
\[
\varphi_1(1)=1
\]
and
\[
\varphi_n(1,a_2,\ldots,a_n)=0
\]
for all $n\geq 2$ and all $a_2,\ldots,a_n\in\mathcal{A}$.
\end{definition}

Now we use $\varphi_n$ to produce a multiplicative moment function. Let $(\mathcal{A},\varphi)$ be a higher-order non-commutative probability space. For
$(\cU,\gamma)\in PS(n)$ and $a_1,\ldots,a_n\in\mathcal{A}$,
we define
\begin{equation}\label{Aux 20}
\varphi_{(\cU,\gamma)}(a_1,\ldots,a_n)
:=
\prod_{U\in\cU}
\varphi_{(1_U,\gamma|_U)}((a_i)_{i\in U}),
\end{equation}
where, if the restriction of $\gamma$ to $U$ consists of the cycles
\[
(i_{1}^{(1)},\ldots,i_{p_1}^{(1)}),\ldots,
(i_{1}^{(r)},\ldots,i_{p_r}^{(r)}),
\]
then we let
\[
\varphi_{(1_U,\gamma|_U)}((a_i)_{i\in U})
:=
\varphi_r(a_{i_{1}^{(1)}}\cdots a_{i_{p_1}^{(1)}},
\ldots,a_{i_{1}^{(r)}}\cdots a_{i_{p_r}^{(r)}}).
\]
Note that this functional is well defined becuase $\varphi_r$ is tracial.

\begin{definition}
Given a higher order non-commutative probability space $(\mathcal{A},(\varphi_n)_{n\geq 1})$, the higher order free cumulants are defined by the recursive relation
\begin{equation}\label{Aux 21}
\varphi_{(\cU,\gamma)}(a_1,\dots,a_n)=\sum_{(\cV,\pi)\in PS_{NC}(\cU,\gamma)}\kappa_{(\cV,\pi)}(a_1,\dots,a_n),
\end{equation}
for any $(\cU,\gamma)\in PS(n)$.
\end{definition}

In particular, for $n_1,\ldots,n_r\geq 1$ with
$n=n_1+\cdots+n_r$, we write
$$
\kappa_{n_1,\ldots,n_r}(a_1,\dots,a_n)
:=
\kappa_{(1_n,\gamma_{n_1,\ldots,n_r})}(a_1,\dots,a_n).
$$

As in the case of the moment functional $\varphi$, the cumulants are multiplicative with respect to the blocks of the partition. More precisely, for $(\cV,\pi)\in PS(n)$,
we have
$$
\kappa_{(\cV,\pi)}(a_1,\ldots,a_n)
=
\prod_{V\in\cV}
\kappa_{(1_V,\pi|_V)}((a_i)_{i\in V}).
$$

The cumulants are uniquely defined by the recursive Equation (\ref{Aux 21}), this is proved in following Lemma.

\begin{lemma}\label{Lemma: Uniqueness of cumulants}
Let $(F_{(\cV,\pi)})_{(\cV,\pi)\in PS(n)}$ be a family satisfying
\begin{equation}\label{Aux 22}
\varphi_{(\cU,\gamma)}(a_1,\dots,a_n)=\sum_{(\cV,\pi)\in PS_{NC}(\cU,\gamma)}F_{(\cV,\pi)}(a_1,\dots,a_n),
\end{equation}
for any $(\cU,\gamma)\in PS(n)$. Then $F_{(\cV,\pi)}(a_1,\dots,a_n)=\kappa_{(\cV,\pi)}(a_1,\dots,a_n)$ for any $(\cV,\pi)\in PS(n)$.
\end{lemma}
\begin{proof}
We proceed by induction over $|(\cV,\pi)|$. If $|(\cV,\pi)|=0$ then necessarily $\cV=0_n$ and $\pi=e$. It is easy to verify that if $PS_{NC}(\cV,\pi)=\{(0_n,e)\}$ and therefore from Equations (\ref{Aux 21}) and $(\ref{Aux 22})$ we get
$$F_{(0_n,e)}(a_1,\dots,a_n)=\varphi_{(0_n,e)}(a_1,\dots,a_n)=\kappa_{(0_n,e)}(a_1,\dots,a_n).$$
Now we suppose it is true for $|(\cV,\pi)|<k$ and prove it for $|(\cV,\pi)|=k$. First of all note that $(\cV,\pi)\in PS_{NC}(\cV,\pi)$ by definition of the product. On the other hand, observe that if $(\cU,\gamma)\in PS_{NC}(\cV,\pi)$ is such that $(\cU,\gamma)\neq (\cV,\pi)$ then $\gamma\neq \pi$, consequently
$$|(\cU,\gamma)|<|(\cU,\gamma)|+|\gamma^{-1}\pi|=|(\cV,\pi)|=k.$$
If we denote $\kappa_{(\cV,\pi)}(\Vec{a}):=\kappa_{(\cV,\pi)}(a_1,\dots,a_n)$ we get from from Equations (\ref{Aux 21}) and (\ref{Aux 22}) and the induction hypothesis
\begin{eqnarray*}
\kappa_{(\cV,\pi)}(\Vec{a})+\sum_{\substack{(\cU,\gamma)\in PS_{NC}(\cV,\pi) \\ (\cU,\gamma)\neq (\cV,\pi)}}\kappa_{(\cU,\gamma)}(\Vec{a}) &=& \varphi_{(\cV,\pi)}(\Vec{a}) \\
&=& F_{(\cV,\pi)}(\Vec{a})+\sum_{\substack{(\cU,\gamma)\in PS_{NC}(\cV,\pi) \\ (\cU,\gamma)\neq (\cV,\pi)}}F_{(\cU,\gamma)}(\Vec{a}) \\
&=& F_{(\cV,\pi)}(\Vec{a})+\sum_{\substack{(\cU,\gamma)\in PS_{NC}(\cV,\pi) \\ (\cU,\gamma)\neq (\cV,\pi)}}\kappa_{(\cU,\gamma)}(\Vec{a}),
\end{eqnarray*}
from where we conclude
$$F_{(\cV,\pi)}(\Vec{a})=\kappa_{(\cV,\pi)}(\Vec{a}).$$
\end{proof}

We are ready to prove our main theorem.

\begin{proof}[Proof of main Theorem \ref{Theorem: Main theorem}]
Note that
\begin{equation}\label{Aux 23}
\varphi_{(\cU,\gamma)}(\Vec{A})=\sum_{(\cW,\sigma)\in PS_{NC}(\cU,\gamma)}\kappa_{(\cW,\sigma)}(\Vec{A}).
\end{equation}
Similarly by definition of the operator $\hat{\cdot}$ we get
\begin{equation}\label{Aux 24}
\varphi_{(\cU,\gamma)}(\Vec{A})=\varphi_{(\hat{\cU},\hat{\gamma})}(\Vec{a}) = \sum_{(\cV,\pi)\in PS_{NC}(\hat{\cU},\hat{\gamma})}\kappa_{(\cV,\pi)}(\Vec{a})
\end{equation}
From Lemma \ref{Lemma: Equivalence of double sums preliminaries} we can rewrite the last summation of Equation (\ref{Aux 24}) as
$$\sum_{(\cW,\sigma)\in PS_{NC}(\cU,\gamma)}\sum_{\substack{(\cV,\pi)\in PS_{NC}(\hat{\cW},\hat{\sigma}) \\ \pi^{-1}\hat{\sigma}\text{ separates }N}}\kappa_{(\cV,\pi)}(\Vec{a}).$$
Therefore
\begin{equation}\label{Aux 25}
\varphi_{(\cU,\gamma)}(\Vec{A})=\sum_{(\cW,\sigma)\in PS_{NC}(\cU,\gamma)}\sum_{\substack{(\cV,\pi)\in PS_{NC}(\hat{\cW},\hat{\sigma}) \\ \pi^{-1}\hat{\sigma}\text{ separates }N}}\kappa_{(\cV,\pi)}(\Vec{a}).
\end{equation}
From Equations (\ref{Aux 23}) and (\ref{Aux 25}) and Lemma \ref{Lemma: Uniqueness of cumulants} we conclude
$$\kappa_{(\cW,\sigma)}(\Vec{A})=\sum_{\substack{(\cV,\pi)\in PS_{NC}(\hat{\cW},\hat{\sigma}) \\ \pi^{-1}\hat{\sigma}\text{ separates }N}}\kappa_{(\cV,\pi)}(\Vec{a}).$$
\end{proof}


\section*{Appendix}

During the proof of our main result Theorem \ref{Theorem: Main theorem} we obtained interesting results that unfortunately were not used. We therefore present these results in here. First of all we introduce a partial order on $PS_{NC}(m_1,\dots,m_r)$. The case $r=2$ was previously addressed in \cite[Section 6]{MingoSpeicherTan2009}, however, the proofs rely heavily on the topology of the second order non-crossing partitioned permutations. In the following, we prove the partial order introduced in \cite[Section 6]{MingoSpeicherTan2009} can be extended to arbitrary order. Our proofs rely only in the algebraic properties of the non-crossing partitioned permutations.

\begin{definition}\label{Definition: order in PS_NC}
Given $(\cV,\pi),(\cU,\gamma)\in PS_{NC}(m_1,\dots,m_r)$ we say 
$$(\cV,\pi)\leq (\cU,\gamma)$$ 
if $(\cV,\pi)$ is non-crossing with respect to $(\cU,\gamma)$, equivalently
$$(\cV,\pi)\cdot (0_{\pi^{-1}\gamma},\pi^{-1}\gamma) = (\cU,\gamma).$$
We set $m=\sum_{i=1}^r m_i$.
\end{definition}

\begin{lemma}
The relation $\leq$ defined in Definition \ref{Definition: order in PS_NC} is a partial order in $PS_{NC}(m_1,\dots,m_r)$.
\end{lemma}
\begin{proof}
We first prove $(\cV,\pi)\leq (\cV,\pi)$, so we need to prove
$$(\cV,\pi)\cdot (0_{\pi^{-1}\pi},\pi^{-1}\pi)=(\cV,\pi).$$
This follows easily from Lemma \ref{Lemma: Equivalence of the product in PS} as $\cV\vee 0_{e}=\cV$ and $|(\cV,\pi)|+|e|=|(\cV,\pi)|$, where $e\in S_m$ denotes the identity permutation. Now we prove if $(\cV,\pi)\leq (\cU,\gamma)$ and $(\cU,\gamma)\leq (\cV,\pi)$ then $(\cV,\pi)=(\cU,\gamma)$. By hypothesis we know
$$(\cV,\pi)\cdot (0_{\pi^{-1}\gamma},\pi^{-1}\gamma)=(\cU,\gamma),$$
and
$$(\cU,\gamma)\cdot (0_{\gamma^{-1}\pi},\gamma^{-1}\pi)=(\cV,\pi).$$
Thus by Lemma \ref{Lemma: Equivalence of the product in PS} we know $\cV \leq \cV\vee 0_{\pi^{-1}\gamma}=\cU$ and $\cU\leq\cU\vee 0_{\gamma^{-1}\pi}= \cV$, hence $\cU=\cV$. Similarly by Lemma \ref{Lemma: Equivalence of the product in PS} we know
$$|(\cV,\pi)|+|\pi^{-1}\gamma|=|(\cU,\gamma)|,$$
and
$$|(\cU,\gamma)|+|\gamma^{-1}\pi|=|(\cV,\pi)|,$$
thus adding them up yields
$$|(\cV,\pi)|+|(\cU,\gamma)|+|\pi^{-1}\gamma|+|\gamma^{-1}\pi|=|(\cV,\pi)|+|(\cU,\gamma)|,$$
hence
$$|\pi^{-1}\gamma|+|\gamma^{-1}\pi|=0.$$
However, the length of a permutation and its inverse is the same as they have the same number of cycles in its cycle decomposition, therefore
$$|\pi^{-1}\gamma|=0 \Leftrightarrow \pi^{-1}\gamma=e \Leftrightarrow \pi=\gamma.$$
We finally prove transitivity, suppose $(\cV,\pi)\leq (\cU,\gamma)$ and $(\cU,\gamma)\leq (\cW,\sigma)$, we aim to prove $(\cV,\pi)\leq (\cW,\sigma)$. Thanks to Lemma \ref{Lemma: Equivalence of the product in PS} we are reduce to proving $\cV\vee 0_{\pi^{-1}\sigma} = \cW$ and $|(\cV,\pi)|+|\pi^{-1}\sigma|=|(\cW,\sigma)|$. We first prove $|(\cV,\pi)|+|\pi^{-1}\sigma|=|(\cW,\sigma)|$. By hypothesis and Lemma \ref{Lemma: Equivalence of the product in PS} we know
\begin{equation}\label{Aux 2}
|(\cV,\pi)|+|\pi^{-1}\gamma|=|(\cU,\gamma)|,
\end{equation}
and,
\begin{equation}\label{Aux 3}
|(\cU,\gamma)|+|\gamma^{-1}\sigma|=|(\cW,\sigma)|.    
\end{equation}
At the same time by hypothesis $(\cV,\pi),(\cU,\gamma),(\cW,\sigma)\leq (1_m,\gamma_{m_1,\dots,m_r})$, hence by Lemma \ref{Lemma: Equivalence of the product in PS}
\begin{equation}\label{Aux 4}
|(\cV,\pi)|+|\pi^{-1}\gamma_{m_1,\dots,m_r}|=|(1_m,\gamma_{m_1,\dots,m_r})|,
\end{equation}
\begin{equation}\label{Aux 5}
|(\cU,\gamma)|+|\gamma^{-1}\gamma_{m_1,\dots,m_r}|=|(1_m,\gamma_{m_1,\dots,m_r})|,
\end{equation}
and
\begin{equation}\label{Aux 6}
|(\cW,\sigma)|+|\sigma^{-1}\gamma_{m_1,\dots,m_r}|=|(1_m,\gamma_{m_1,\dots,m_r})|.
\end{equation}
From Equations (\ref{Aux 4}) and (\ref{Aux 5}) we get
$$|(\cU,\gamma)|-|(\cV,\pi)|=|\pi^{-1}\gamma_{m_1,\dots,m_r}|-|\gamma^{-1}\gamma_{m_1,\dots,m_r}|,$$
combining this with Equation \ref{Aux 2} yields
\begin{equation}\label{Aux 7}
|\pi^{-1}\gamma|=|\pi^{-1}\gamma_{m_1,\dots,m_r}|-|\gamma^{-1}\gamma_{m_1,\dots,m_r}|.
\end{equation}
Similarly we get
\begin{equation}\label{Aux 8}
|\gamma^{-1}\sigma|=|\gamma^{-1}\gamma_{m_1,\dots,m_r}|-|\sigma^{-1}\gamma_{m_1,\dots,m_r}|.
\end{equation}
Adding Equations (\ref{Aux 7}) and (\ref{Aux 8}) upp yields
\begin{equation}\label{Aux 9}
|\pi^{-1}\gamma|+|\gamma^{-1}\sigma|=|\pi^{-1}\gamma_{m_1,\dots,m_r}|-|\sigma^{-1}\gamma_{m_1,\dots,m_r}|
\end{equation}
Finally using the triangle inequality (twice) in Equation (\ref{Aux 9}) gives
$$|\pi^{-1}\sigma|\leq |\pi^{-1}\gamma|+|\gamma^{-1}\sigma|=|\pi^{-1}\gamma_{m_1,\dots,m_r}|-|\sigma^{-1}\gamma_{m_1,\dots,m_r}|\leq |\pi^{-1}\sigma|,$$
thus all must be equality and therefore
\begin{equation}\label{Aux 10}
|\pi^{-1}\sigma|=|\pi^{-1}\gamma|+|\gamma^{-1}\sigma|.
\end{equation}
Finally from Equations (\ref{Aux 2}) and (\ref{Aux 3}) we have
$$|(\cW,\sigma)|=|(\cV,\pi)|+|\pi^{-1}\gamma|+|\gamma^{-1}\sigma|=|(\cV,\pi)|+|\pi^{-1}\sigma|,$$
where the last equality follows from Equation (\ref{Aux 10}). Secondly, we prove $\cV\vee 0_{\pi^{-1}\sigma} = \cW$. By Lemma \ref{Lemma: Equivalence of the product in PS} we know
$$\cV\vee 0_{\pi^{-1}\gamma}= \cU \text{ and } \cU\vee 0_{\gamma^{-1}\sigma}=\cW,$$
hence
$$\cW = \cU\vee 0_{\gamma^{-1}\sigma} = \cV\vee 0_{\pi^{-1}\gamma}\vee 0_{\gamma^{-1}\sigma}=\cV\vee 0_{\pi^{-1}\sigma},$$
where the last equality follows from Equation (\ref{Aux 10}) and Proposition \ref{Proposition: Join of equality in triangle inequality}. This fihishes the proof.
\end{proof}

\begin{remark}
It is interesting to note that reflexivity and antisymmetry of $\leq$ holds in $PS(m)$ while transitivity requires $\pi,\sigma,\gamma\in PS_{NC}(m_1,\dots,m_r)$.
\end{remark}

While trying to replicate the proof of first order we observe that
\begin{equation}\label{Aux 26}
\varphi_{(\cU,\gamma)}(\Vec{a})=\sum_{\substack{(\cV,\pi)\in PS_{NC}(m_1,\dots,m_r) \\ (\cV,\pi)\leq (\cU,\gamma)}}\kappa_{(\cV,\pi)}(\Vec{a}),
\end{equation}
is in general false since restricting to $PS_{NC}(m_1,\dots,m_r)$ excludes some partitioned permutations $(\cV,\pi)$. For instance consider $r=2$ and $m_1=m_2=1$. Now take $(\cU,\gamma)=(1_2,(1,2))$. Observe that $PS_{NC}(1,1)$ consist of the partitioned permutations $(1_2,(1)(2))$ and $(1_2,(1,2))$ so that if we use (\ref{Aux 26}) we get
$$\varphi_{(\cU,\gamma)}(\Vec{a})=\kappa_{(1_2,(1,2))}(\Vec{a}),$$
as only $(1_2,(1,2))\leq (1_2,(1,2))$. However the moment-cumulant relation says
\begin{equation*}
\varphi_{(\cU,\gamma)}(\Vec{a})=\sum_{\substack{(\cV,\pi)\in PS_{NC}(1_2,(1,2))}}\kappa_{(\cV,\pi)}(\Vec{a})=\kappa_{(1_2,(1,2))}(\Vec{a})+\kappa_{(\{1\}\{2\},(1)(2))}(\Vec{a}),
\end{equation*}
as $(\{1\}\{2\},(1)(2))\in PS_{NC}(\cU,\gamma)$. So Equation (\ref{Aux 26}) doesn't preserve the moment-cumulant relation although we were able to find a partial order.

The last result we obtained establishes that the map $\hat{\cdot}$ preserves the non-crossing property as in first order case.

\begin{lemma}
Let $m_1,\dots,m_r$ be positive integers such that
$m=m_1+\cdots+m_r$ and let $n_1,\dots,n_m\geq 1$ and $n=\sum_{i=1}^m n_i$. For $1\leq j\leq r$, let
\[
p_j=\sum_{i=m_1+\cdots+m_{j-1}+1}^{m_1+\cdots+m_j}n_i.
\]
If $(\cU,\gamma)\in PS_{NC}(m_1,\dots,m_r)$, then
\[
(\hat{\cU},\hat{\gamma})\in PS_{NC}(p_1,\dots,p_r).
\]
\end{lemma}

\begin{proof}
Let $\delta=\gamma_{m_1,\dots,m_r}$ and observe that
\[
\hat{\delta}=\gamma_{p_1,\dots,p_r}
\text{ and }
\hat{1}_m=1_n.
\]
Since $(\cU,\gamma)\in PS_{NC}(m_1,\dots,m_r)$,
we have
\[
(\cU,\gamma)\cdot
(0_{\gamma^{-1}\delta},\gamma^{-1}\delta)
=(1_m,\delta).
\]
By Lemma \ref{Lemma: Hat and product compatibility} we obtain
\[
(\hat{\cU},\hat{\gamma})\cdot
(0_{\hat{\gamma}^{-1}\hat{\delta}},
\hat{\gamma}^{-1}\hat{\delta})
=(1_n,\hat{\delta}).
\]
Consequently,
\[
(\hat{\cU},\hat{\gamma})
\in PS_{NC}(p_1,\dots,p_r),
\]
as desired.
\end{proof}

\end{document}